\documentclass{article}
\usepackage{graphicx} 
\usepackage[T1]{fontenc}
\usepackage{amsfonts}
\usepackage{amsmath}
\usepackage{amsthm}
\usepackage{amssymb}
\usepackage{enumerate}
\usepackage{hyperref}

\newtheorem{theorem}{Theorem}
\newtheorem{lemma}[theorem]{Lemma}
\newtheorem{corollary}[theorem]{Corollary}

\theoremstyle{definition}

\newtheorem{remark}[theorem]{Remark}
\newtheorem*{conjecture*}{Conjecture}
\newtheorem*{theorem*}{Main Theorem}

\newcommand{\CC}{\mathbb C}
\newcommand{\ZZ}{\mathbb Z}
\newcommand{\QQ}{\mathbb Q}

\newcommand{\aaa}{\mathfrak{a}_{univ}}

\DeclareMathOperator{\Spec}{Spec}
\DeclareMathOperator{\Hilb}{Hilb}
\DeclareMathOperator{\Hom}{Hom}
\DeclareMathOperator{\Id}{Id}
\DeclareMathOperator{\HH}{H}

\title{Non-Gorenstein singularities of the smoothable component of the Hilbert scheme}
\author{Maciej Ga{\l}\k{a}zka, Mateusz Micha{\l}ek}
\date{December 2026}

\begin{document}

\maketitle
\begin{abstract}
    We prove that the smoothable component of the Hilbert scheme of finte subschemes of an affine space may have non-Gorenstein singularities. 
\end{abstract}
\section{Introduction}

The Hilbert scheme $\Hilb_d(\CC^N)$ of finite length $d$ subschemes of an affine space $\CC^N$ has been the subject of intensive studies, with many great results \cite{Fogarty1968, Haiman2001, Jelisiejew2019, FarkasPandharipandeSammartano}. However, many of its basic properties for various $d$ and $N$ remain unknown \cite{JelisiejewOpenProblems}.

In this article we study the smoothable component $\HH_{d,N}$, defined as the closure in $\Hilb_d(\CC^N)$ of the locus of $d$ reduced points. This is an irreducible component of dimension $dN$ of  $\Hilb_d(\CC^N)$, with its reduced structure. Even for this easiest component, we do not know much about its singularities.  The following conjecture is a weakening of Haiman's \cite[Conjecture 5.2.1]{Haiman2001}.

\begin{conjecture*}
    For every $d$ and $N$ the variety $\HH_{d,N}$ is normal and Cohen-Macaulay.
\end{conjecture*}

In this article we provide a first example of a point $P_0$ on $\HH_{d,N}$ that has a non-Gorenstein type singularity. Very explicitly we take $d=10$, $N=9$ and the scheme defined by the fat point $I_0:=(x_1,\dots,x_9)^2$. Our method of proof is simple. We first establish a $GL(9)$-invariant affine neighbourhood $\Spec R\subset \HH_{10,9}$ of $P_0$ and a $\CC^*$ action, such that $P_0$ is the sink on $\Spec R$. Thus, if $P_0$ were Gorenstein, so would $R$. Hence, the canonical sheaf over $R$ would be a $GL(9)$-linearized line bundle $\omega$. Next, we apply our main technical Lemma \ref{lem:action}, that is of independent interest and not related to geometry of the Hilbert scheme. It says that $\omega$ is free and the $GL(9)$ action at $1$-parameter subgroup fixed points is given by a fixed power of the determinant. Inspired by \cite[Proof of Proposition 4.2]{gks}, we consider an explicit point $P_1\in \Spec R$ that is invariant under a different one-parameter subgroup and is smooth in $\Spec R$. The fact that the action on $\omega_{P_1}$ is given by a power of a determinant gives a necessary divisibility condition on the weight of the action. However, direct computation of weights of the action on the tangent space to $\HH_{10,9}$ at $P_1$ contradicts this divisibility. We obtain our main theorem.

\begin{theorem*}
    The smoothable component of the Hilbert scheme $\Hilb_{10}(\CC^9)$ has singularities that are not of Gorenstein type.
\end{theorem*}

The complete proof we give is computer free. However, the exact computation of weights of the action on the tangent space to $P_1$ may also be done explicitly in Macaulay2, see Remark \ref{rem:m2_computation}.

It is very important to point to related results. In \cite{Lee2010}, Lee claimed to have found a non-Cohen-Macaulay point of the smoothable component. We were informed by Jelisiejew and Sammartano in a private conversation that this proof contains a gap. The problem is that a claimed local minimal generator of the ideal of the smoothable component is \emph{not} a minimal generator. We independently verified it. This invalidates a crucial part of the proof and leaves the CM question open. A few weeks after a first version of this article appeared online, Ercan \cite{Ercan2026} proved that the isospectral Hilbert scheme does not have to be normal. That preprint still states the result of Lee, however we believe this does not directly affect the proof of nonnormality. Ercan's result does \emph{not} imply nonnormality of the smoothable component, or our result, although it does disprove \cite[Conjecture 5.2.1]{Haiman2001}.

\section*{Acknowledgements}
We thank Joachim Jelisiejew and Alessio Sammartano for pointing us towards the question and many interesting discussions. While the article is completely human written, the first, main ideas came from ChatGPT Astra. We believe our article is much easier and better than the path first suggested by AI, still it would not exist without it. The authors are supported by the Deutsche Forschungsgemeinschaft (DFG, German Research Foundation) - project number 580118961.

\section{Proof of the main result}
\subsection{Local charts of the Hilbert scheme}\label{ssec:local_charts}
We start by recalling a known description of local, affine charts of the Hilbert scheme. Our exposition is based on \cite[Tag~0B94]{Stacks}. 
Later we will adapt the general results to the specific case of the neighborhood of the point represented by \[I_0=(x_1,\dots,x_9)^2\subset A=\CC[x_1,\dots,x_9].\]
In general, let $A$ be a polynomial ring $\CC[x_1,\dots,x_N]$. Let $I$ be an ideal of $A$ and assume that $\dim_\CC A/I=d$. Pick $W=\{f_1,\dots,f_d\}\subset A$, so that the classes of the elements of $W$ form a linear basis of the finite algebra $A/I$. By  \cite[Tag~0B99]{Stacks} there is an affine neighborhood of the point $\Spec A/I$ in the Hilbert scheme given as a spectrum of the ring $R_{univ}:=\CC[c^m_{kl},b^l,b^l_i]/\aaa$, where $m,k,l$ are indices, both used in upper and lower script, ranging from $1$ to $d$ and $i$ from $1$ to $N$. The ideal $\aaa$ is constructed in two steps. First, we have three types of relations that define a subideal $\aaa'\subset\aaa$:
\begin{enumerate}
    \item $c^m_{lk}-c^m_{kl}$,
    \item $\sum_{m=1}^dc^m_{lk}c^p_{mn}-\sum_{q=1}^dc^p_{lq}c^q_{kn}$,
    \item $\sum_l b^lc^m_{lk}-\delta_{km}$, where $\delta$ is the Kronecker delta.
\end{enumerate}
Let $R_0=\CC[c^m_{kl},b^l,b^l_i]/\aaa'$.
 Let $B_{0}$ be a free $R_{0}$-module with basis $e_1,\dots,e_d$ and multiplication defined by $e_ke_l=\sum_mc^m_{kl}e_m$. Let $\psi_0:A\otimes_\CC R_{0}\rightarrow B_{0}$ be the $R_{0}$-algebra map defined by: $\psi_0(1\otimes 1)=\sum_l b^l e_l$ and $\psi_0(x_i\otimes 1)=\sum_l b^l_i e_l$. Define $h^m_l\in \CC[c^m_{kl},b^l,b^l_i]$ as any representatives satisfying the relations: $\psi_0(f_l\otimes 1)-e_l=\sum_m \overline{h^m_l}e_m$, where $\overline{h^m_l}\in R_0$. The additional generators of $\aaa$ are:
 \begin{enumerate}[ \quad 4.]
     \item All polynomials $h^m_l$.
 \end{enumerate}

 In our setting, we take $I:=I_0$, $f_1=1$ and $f_{i}=x_{i-1}$ for $i=2,\dots,10$. The first relations allow us to keep only $c^m_{kl}$ for $k\leq l$. We have $\psi_0(f_1\otimes 1)=\sum_l b^le_l$. Thus, the generators $h^m_1$ from point four give us $b^1-1$ and $b^i$ for $i\geq 2$ and we may remove all $b^l$. Then the generators in point three allow us to remove $c^m_{1k}$. Finally, for $1\leq i\leq 9$ we have $\psi_0(f_{i+1}\otimes 1)=\sum_{l=1}^{10} b^l_i e_l$ which eliminates all $b^l_i$. 
 
 We are thus left with coefficients $c^m_{kl}$ for $2\leq k\leq l\leq 10$, $1\leq m\leq 10$ and the equations induced by quadrics of type two. This gives us a local neighbourhood of the point $P_0$ corresponding to $I_0$ in $\Hilb_{10}(\CC^9)$. The final description we obtain is explicit and simple. For an algebra $A/I$ in the given affine neighbourhood for $2\leq k\leq l\leq 10$ we have:
 \[x_{k-1}x_{l-1}=c^1_{kl}+\sum_{m=1}^9 c^{m+1}_{kl}x_m \text{ for }2\leq k\leq l\leq 10.\]
 The equations in the Hilbert scheme come from the fact that $c^m_{kl}$ must satisfy associativity relations. 
 We denote the affine neighbourhood of $P_0$ described above by $\Spec R_{univ}$, where $R_{univ}=\CC[c^m_{lk}]/\aaa$. In particular, this affine neighbourhood comes with a distinguished embedding in the affine space $\Spec S=\CC^{450}$, where $S=\CC[c^m_{lk}|2\leq k\leq l\leq 10, \ 1\leq m\leq 10]$. 
 
 We note that the natural $GL(9)$-action induces an action on the smoothable component and on the affine neighbourhood $\Spec R_{univ}$.
Thus, the canonical $\CC^*$-action on $\CC^9$ rescaling the coordinates with weight one, induces the action on the Hilbert scheme. Further, the action restricts to $\Spec R_{univ}$ and is given by:
 \[t\cdot c^1_{kl}=t^2c^1_{kl}\text{  and  }t\cdot c^m_{kl}=tc^m_{kl} \text{ for }m\neq 1.\]
 \begin{lemma}
     For any point $P\in \Spec R_{univ}$ we have $\lim_{t\rightarrow 0}t\cdot P=P_0$.
 \end{lemma}
 \begin{proof}
     The $\CC^*$ action extends to $\Spec S$. For every point of $P\in \Spec S$ we have $\lim_{t\rightarrow 0}t\cdot P=0$. As $0\in \Spec S$ corresponds to $P_0\in \Spec R_{univ}$ the statement follows.
 \end{proof}
 Let $\Spec R\subset \Spec R_{univ}$ be the closed subscheme that is the intersection of the smoothable component of the Hilbert scheme and $\Spec R_{univ}$. Note that $P_0\in \Spec R$ and $R$ is an integral domain. Further, $GL(9)$ acts on $R$.
 \begin{corollary}\label{cor:contraction}
     For any point $P\in \Spec R$ we have $\lim_{t\rightarrow 0}t\cdot P=P_0$.
 \end{corollary}
 \begin{corollary}\label{cor:R is gor}
     If the local ring of $P_0\in \Spec R$ is Gorenstein, then $R$ is Gorenstein. 
 \end{corollary}
\begin{proof}
    By \cite[Tag~0DW9]{Stacks} the locus of Gorenstein points in $\Spec R$ is open. 
    By Corollary \ref{cor:contraction}, the point $P_0$ is in the orbit closure of any closed point. The statement follows.
\end{proof}
Let $\omega_R$ be the dualizing module over $R$. The following known facts will be essential in our proof.
\begin{lemma}
If the local ring of $P_0\in \Spec R$ is Gorenstein, then $\omega_R$ is locally free of rank one.
\end{lemma}
 \begin{proof}
     By Corollary \ref{cor:R is gor} we know that $R$ is a Gorenstein ring. The conclusion follows by \cite[Tag~0DW9]{Stacks}.
 \end{proof}

\subsection{Commutative algebra lemmas}
\begin{lemma}\label{lem:action}
Let $R$ be a positively graded $\CC$-algebra, which is also a domain, and $R_0 = \CC$. Let $\mathfrak{m} = \bigoplus_{k > 0} R_k$. Let $M$ be a graded torsion-free $R$-module, with grading bounded from below. 
\begin{enumerate}[(a)]
\item Assume that $M_{\mathfrak{m}}$ is free of rank one.
Then $M$ is free of rank one.    
\item Assume further that $GL(l)$ acts on $R$ for some $l \in \mathbb{N}$  such that $t \Id_l$ acts on $R_d$ by $t^{-d}$, and we consider an action of $GL(l)$ on $M$ which makes it an equivariant $R$-module. Then for some integer $k$ we have 
\begin{equation*}
  g \cdot s = \det(g)^k s \text{ for } g\in GL(l).
\end{equation*}
\end{enumerate}
\end{lemma}
\begin{proof}
  We prove Part~(a) that essentially follows by graded Nakayama lemma. Since $M_{\mathfrak{m}}$ is free of rank one, the quotient $M/\mathfrak{m} M$ is a one-dimensional vector space over $\CC$. Take a non-zero element of this vector space, and let $s \in M$ be any of its homogeneous  lifts. We prove that $M = Rs$. Let $Q = M/Rs$, and assume that $Q$ is non-zero. But $Q = \mathfrak{m} Q$. Let $d$ be the least degree such that $Q_d$ is non-zero. Then
  \begin{equation*}
    Q_d = \sum_{a > 0} R_a Q_{d-a} = 0, 
  \end{equation*}
  which is a contradiction. Hence, we know that $M = Rs$, and torsion-freeness implies that $M$ is free of rank one.

  We proceed to the proof of Part~(b). For each $g \in GL(l)$, the section $g\cdot s$ is another generator of $M$, hence $g\cdot s = \chi(g) s$ for a unit $\chi(g) \in R^*$. The map $\chi :GL(l) \to \CC^*$ is a group homomorphism. It is algebraic, since it is also a representation on the one-dimensional space $M/\mathfrak{m} M$. Hence $\chi(g) = \det(g)^k$ for some $k \in \ZZ$
\end{proof}

\begin{lemma}\label{lem:determinant_power}
    Let $U$ be an integral affine variety with a $GL(l)$-action. Suppose the scalar action extends to $c : \CC^1 \times U \to U$ with $c(0,x) = o$ for every $x$, where $o$ is $GL(l)$-fixed. Suppose $\lambda : \CC^* \to GL(l)$ is a one-parameter subgroup. If the stalk $\mathcal{O}_{U,o}$ is Gorenstein, then, for some $k \in \ZZ$, for any smooth, $\lambda$-fixed point $q$ we have
    \begin{equation*}
      \det ( d\lambda(u)\mid_{T_q U})  = \det (\lambda(u))^k.
    \end{equation*}
\end{lemma}
\begin{proof}
    The non-Gorenstein locus is closed  and invariant under scalars. If it were non-empty, its closure under the contraction would contain $o$. Thus $U$ is Gorenstein. To finish the proof, we use Lemma~\ref{lem:action} for the anticanonical bundle $\omega_U^\vee$, noting that at a smooth point the fiber of the anticanonical bundle is the top exterior power of the tangent space.
\end{proof}

\subsection{An auxiliary point}

\begin{remark}
    In this and the next subsection, we use the following convention. If $\CC^*$ acts on vector spaces $V_1$ and $V_2$ with weights $r_1$ and $r_2$, respectively, then this induces an action on $\Hom(V_1,V_2)$ of weight $r_2 - r_1$
\end{remark}

Let $S = \QQ[a,b,c,d,e]$ and let $J$ be the ideal generated by
\begin{align*}
    ae - a^2, 3b^2 - ab - 10ac, bc - 3ad, \\
    3bd - 8 a^2 + ad, 3be - a^2 + 4ab, c^2 -3a^2, \\
    cd - a^2 + 2ab, ce + ac, 3d^2 + ab + 4ac, \\
    3de - ac + 2ad, 3e^2 + a^2 - 2ad.
\end{align*}
This example is taken from \cite[Proposition~4.2]{gks}. There it is shown that the algebra $A = S/J$ is a smooth point of the Hilbert scheme $\Hilb_{10}(\CC^5)$, and that it lies on the smoothable component. The Hilbert function of $A$ is $(1,5,4)$.

Since $J$ is a homogeneous ideal, the tangent space of the Hilbert scheme at $[J]$ splits into weight spaces with respect to the standard action of $\CC^*$. We have
\begin{equation*}
  T_{[J]} \Hilb_{10}(\CC^5) = \CC(0)^{44} \oplus \CC(-1)^5 \oplus \CC(r), \text{ where } r\in \{-1,-2\},
\end{equation*}
where $\CC(i)$ denotes a one-dimensional vector space with torus weight $i$.
We explain why this decomposition holds. We know that
\begin{equation*}
    T_{[J]}\Hilb_{10}(\CC^5) = \Hom_S(J, S/J).
\end{equation*}
Since $J$ is generated in degree $2$, an element of the tangent space is determined by three linear maps $J_2 \to (S/J)_0$, $J_2 \to (S/J)_1$ and $J_2 \to (S/J)_2$. As $(S/J)_i$ is zero for $i \geq 3$, any linear map $J_2\to (S/J)_2$ will give rise to a homomorphism of $S$-modules. This gives the space $\CC(0)^{44}$. 
Translations in $\CC^5$ give $5$ independent weight $-1$ directions. However, from $\cite{gks}$, we know that this is a smooth point of the Hilbert scheme, so the tangent space is of dimension $50$, which leaves only one weight space. This can be of weight $-1$ or $-2$.

\begin{remark}
    \label{rem:m2_computation}
    In fact, it can be computed in Macaulay2 that $r = -1$.
\end{remark}

We embed the point $\Spec(S/J)$ in a bigger affine space. Choose quadrics $q_1,q_2,q_3, q_4 \in S_2$, whose classes form a basis of $A_2$, and set
\begin{equation*}
  I = J + (y_1 - q_1,\ldots, y_4 - q_4).
\end{equation*}
It is an ideal in the ring $\CC[a,b,c,d,e,y_1,y_2,y_3,y_4]$. This gives an embedding of $\Spec A$ into $\CC^9$. By its construction, the corresponding point $P_1$ of the Hilbert scheme $\Hilb_{10}(\CC^9)$ belongs to $U=\Spec R$. This point is fixed by
\begin{equation*}
   \lambda(u) = \operatorname{diag}(u \Id_5, u^2 \Id_4), \, \det \lambda(u) = u^{13}.
\end{equation*}
If we set $y_j' = y_j - q_j$ for $j = 1,2,3,4$, this gives a decomposition of the conormal module:
\begin{equation*}
  I/I^2 \cong J/J^2 \oplus \bigoplus_{j=1}^4 A y_j'.
\end{equation*}
Each summand $\Hom_A(A y_j', A)$ has weights $-2,-1,0$ with multiplicities $1,5,4$. Then the tangent space is
\begin{equation*}
    T_{P_1} \Hilb_{10}(\CC^9) \cong T_{[J]} \Hilb_{10}(\CC^5) \oplus \CC(-2)^{\oplus 4} \oplus \CC(-1)^{\oplus 20} \oplus \CC(0)^{\oplus 16}.
\end{equation*}

\subsection{Final contradiction}
The variety $\Spec R$ from Subsection~\ref{ssec:local_charts} is  $GL(9)$-invariant, and all the conditions of Lemma~\ref{lem:determinant_power} (with $o$ = $P_0$ and $q = P_1$) are satisfied.

We calculate the weight on the determinant representation of the tangent space of $\Hilb_{10}(\CC^9)$ at $P_1$. It is $-33+r$ (where $r \in \{-1,-2\}$), which is not divisible by $13$, a contradiction.

\bibliographystyle{plain}
\bibliography{biblio}

@unpublished{gks,
  author = {Ga{\l}\k{a}zka, Maciej and Keneshlou, Hanieh and {\v S}ivic, Klemen},
  title = {Components of {H}ilbert schemes of low degree and smoothable algebras},
  year = {2025},
  note={arXiv:2512.09428},
}

@misc{stacks,
    shorthand    = {Stacks},
    author       = {The {Stacks Project Authors}},
    title        = {\textit{Stacks Project}},
    howpublished = {\url{https://stacks.math.columbia.edu}},
    year         = {2026},
 }

@article{Fogarty1968,
  author  = {Fogarty, John},
  title   = {Algebraic families on an algebraic surface},
  journal = {American Journal of Mathematics},
  volume  = {90},
  number  = {2},
  pages   = {511--521},
  year    = {1968},
  doi     = {10.2307/2373541}
}

@article{Haiman2001,
  author  = {Haiman, Mark},
  title   = {Hilbert schemes, polygraphs and the
             {Macdonald} positivity conjecture},
  journal = {Journal of the American Mathematical Society},
  volume  = {14},
  number  = {4},
  pages   = {941--1006},
  year    = {2001},
  eprint  = {math/0010246},
  archivePrefix = {arXiv}
}

@article{Lee2010,
  author  = {Lee, Kyungyong},
  title   = {The singularities of the principal component
             of the {Hilbert} scheme of points},
  journal = {Journal of Algebra},
  volume  = {324},
  number  = {6},
  pages   = {1347--1363},
  year    = {2010},
  doi     = {10.1016/j.jalgebra.2010.07.001},
  eprint  = {0805.3672},
  archivePrefix = {arXiv},
  primaryClass = {math.AG}
}

@article{Jelisiejew2019,
  author  = {Jelisiejew, Joachim},
  title   = {Elementary components of {Hilbert} schemes
             of points},
  journal = {Journal of the London Mathematical Society},
  volume  = {100},
  number  = {1},
  pages   = {249--272},
  year    = {2019},
  doi     = {10.1112/jlms.12212}
}

@article{FarkasPandharipandeSammartano,
title={Irrational components of the {H}ilbert scheme of points},
volume={14},
DOI={10.1017/fms.2026.10285},
journal={Forum of Mathematics, Sigma}, author={Farkas, Gavril and Pandharipande, Rahul and Sammartano, Alessio},
year={2026},
pages={e138},
}

@misc{JelisiejewOpenProblems,
  author  = {Jelisiejew, Joachim},
  title   = {Open problems in deformations of
             {Artinian} algebras, {Hilbert} schemes
             and around},
  year    = {2023},
  eprint  = {2307.08777},
  archivePrefix = {arXiv},
  primaryClass = {math.AG}
}

@misc{Ercan2026,
  author  = {Ercan, Eren},
  title   = {Counterexamples to {Haiman}'s conjectures
             in every dimension greater than two},
  year    = {2026},
  eprint  = {2611.41207},
  archivePrefix = {arXiv},
  primaryClass = {math.AG}
}

\end{document}